\documentclass[11pt,letterpaper,reqno]{amsart}
\usepackage{amsmath,amssymb}
\usepackage[letterpaper,margin=1in,includeheadfoot,headheight=12pt,
  headsep=14pt,footskip=20pt]{geometry}
\usepackage[unicode,hidelinks]{hyperref}
\hypersetup{pdftitle={Subcompleteness under subexponential perturbations},
  pdfauthor={Aimin Guo}}

\numberwithin{equation}{section}
\newtheorem{theorem}{Theorem}[section]
\newtheorem{lemma}[theorem]{Lemma}
\newtheorem{corollary}[theorem]{Corollary}
\newtheorem{proposition}[theorem]{Proposition}
\theoremstyle{definition}
\newtheorem{question}{Question}
\newcommand{\N}{\mathbb N}
\newcommand{\Nzero}{\mathbb N_0}
\newcommand{\Z}{\mathbb Z}
\newcommand{\T}{\mathbb T}
\newcommand{\FS}{\operatorname{FS}}
\newcommand{\ip}[2]{[#1,#2]_{\Z}}
\newcommand{\dist}[1]{\left\|#1\right\|}
\allowdisplaybreaks[1]

\makeatletter
\@ifundefined{subjclassname@2020}{%
  \@namedef{subjclassname@2020}{\textup{2020} Mathematics Subject Classification}%
}{}
\renewcommand{\section}{\@startsection{section}{1}{\z@}%
  {12pt plus 4pt minus 2pt}{6pt}{\normalfont\bfseries}}
\makeatother

\title[Subcompleteness under perturbations]
{Subcompleteness under subexponential perturbations}
\author{Aimin Guo}
\address{School of Mathematics and Statistics, Anhui Normal University,\newline
Wuhu 241002, \mbox{Anhui}, P. R. China}
\email{18339681864@163.com}

\begin{document}

\begin{abstract}
Let \(E(n)\ge1\) be nondecreasing with \(\log E(n)=o(n)\).
If \(\sum_n1/E(n)=\infty\), we construct a strictly increasing
sequence of positive integers \(S=(s_n)\) with \(s_n^{1/n}\to2\).
For this \(S\) and every \(K>0\), each sequence \(T=(t_n)\) of
positive integers satisfying \(|t_n-s_n|\le K E(n)\) for all
\(n\ge1\) is strongly subcomplete.
Each such \(T\) is strongly complete if and only if, for every prime
\(p\), infinitely many of its terms are coprime to \(p\).
If the series converges, Burr and Erd\H{o}s's perturbation theorem
gives an \(O(E(n))\) perturbation destroying subcompleteness for
every reference sequence.
The logarithmic case gives a single reference sequence that
answers two questions of Burr and Erd\H{o}s.
\end{abstract}

\maketitle

\section{Introduction}

For a sequence \(A=(a_i)_{i\in I}\) of positive integers with
index set \(I\), write
\[
 \FS(A)=\left\{\sum_{i\in F}a_i:F\subseteq I,\ F\text{ finite}\right\}.
\]
We include the empty sum. Terms at distinct indices may have the
same value. For a set \(X\), write \(\#X\) for its cardinality.
For a set \(F\) of indices, \(A\setminus F\) is the sequence
obtained by deleting those indices.

We use \(\Z,\mathbb Q,\mathbb R\) for the integers, rationals,
and reals. We write
\[
 \N=\{1,2,\ldots\},\qquad \Nzero=\N\cup\{0\},\qquad
 \ip ab=[a,b]\cap\Z,\qquad \T=\mathbb R/\Z.
\]
For a set \(X\) and integers \(a,d\), write
\(a+dX=\{a+dx:x\in X\}\).

We use \(\log\) for the natural logarithm
and \(\log_2\) for the logarithm to base two.
For real \(x\), \(\lfloor x\rfloor\) and \(\lceil x\rceil\) are
its floor and ceiling. For \(x\in\mathbb R\), let \(\dist{x}\) be its distance to the
nearest integer. This distance is unchanged by adding an integer,
so it is also defined on \(\T\).

A sequence is \emph{complete} if its subset sums contain every
sufficiently large integer. It is \emph{subcomplete} if its subset
sums contain an infinite arithmetic progression. Either property is
\emph{strong} if it holds after every finite deletion of indices.
For example, \((2^n)_{n\ge1}\) is strongly subcomplete. After a
finite deletion it still contains a tail \((2^n)_{n\ge m}\),
whose subset sums contain \(2^m\Nzero\) by binary expansion.
All its terms are even, so it is incomplete.

An \(O(E(n))\) perturbation of \(S=(s_n)\) is a sequence of positive
integers \(T=(t_n)\) with \(|t_n-s_n|\le K E(n)\) for all \(n\)
and some constant \(K>0\). We call \(S\) the reference sequence.
The terms of \(T\) may repeat or occur out of order. Rounding up to even integers gives
\[
 t_n=2\lceil s_n/2\rceil,\qquad
 0\le t_n-s_n\le1,\qquad \FS(T)\subseteq 2\Z.
\]
Thus even bounded errors can destroy completeness. We ask when
the subset sums still contain an infinite arithmetic progression.

Graham studied completeness for polynomial values \cite{graham-poly}.
Burr showed that a sequence \(P(n)+O(n^b)\) of positive integers is
subcomplete when \(P\) is a nonconstant polynomial with positive
leading coefficient and \(0\le b<1\). He also showed that it is
complete if, for each prime \(p\), infinitely many terms are coprime
to \(p\) \cite[Theorems~1 and~3]{burr}.

For exponential sequences, Graham determined completeness of
\((\lfloor t\lambda^n\rfloor)\) in the range \(0<t<1\) and
\(1<\lambda<2\) \cite{graham-exponential}. Van Doorn treated
further values of \(t\) and \(\lambda\) \cite{vandoorn}.
Burr and Erd\H{o}s gave examples
of strongly complete sequences with \(s_n^{1/n}\to2\)
\cite[Theorem~3.8]{BE}.

Burr and Erd\H{o}s showed that if \((x_n)\) is a sequence of
positive integers and \(\sum_n1/x_n\) is sufficiently small,
every reference sequence \(S\) admits a perturbation with
\(0\le t_n-s_n\le x_n\) that destroys subcompleteness
\cite[Theorem~2.1]{BE}. For \(a>1\), taking
\(x_n=\lceil Cn^a\rceil\) with \(C\) large gives a destructive
\(O(n^a)\) perturbation. Burr and Erd\H{o}s left the linear bound
open and asked
the following two questions \cite[\S4, p.~454]{BE}.

\begin{question}\label{q:linear}
Does every sequence \(S=(s_n)\) of positive integers admit a
perturbation \(t_n=s_n+O(n)\) that destroys subcompleteness?
\end{question}

\begin{question}\label{q:superpoly}
Is there a single sequence \(S=(s_n)\) growing faster than every
polynomial such that, for every \(\varepsilon>0\), every perturbation
\(t_n=s_n+O(n^{1-\varepsilon})\) is subcomplete?
\end{question}

Burr and Erd\H{o}s also observed that a superpolynomial
reference sequence can be constructed once the sublinear power
bound is specified \cite[\S4, p.~454]{BE}. In
Question~\ref{q:superpoly}, the sequence must be fixed before
choosing the bound.

Corollary~\ref{cor:log-endpoint} gives a single sequence with
\(s_n^{1/n}\to2\) whose \(O(n\log n)\) perturbations are all
strongly subcomplete. This gives a negative answer to
Question~\ref{q:linear} and an affirmative answer to
Question~\ref{q:superpoly}.

The existence problem can be posed for any nondecreasing error
bound \(E(n)\ge1\). The subexponential condition
\(\log E(n)=o(n)\) means that for every \(\eta>0\), we have
\(E(n)\le e^{\eta n}\) for all sufficiently large \(n\).
In this range, the criterion is divergence of \(\sum_n1/E(n)\).

\begin{theorem}\label{thm:subexp}
Let \(E\colon\N\to[1,\infty)\) be nondecreasing and satisfy
\(\log E(n)=o(n)\). The following are equivalent.
\begin{enumerate}
\item \(\displaystyle\sum_{n\ge1}1/E(n)=\infty\).
\item\label{item:robust-reference} There exists a strictly increasing sequence \(S=(s_n)\) of
positive integers with \(s_n^{1/n}\to2\) such that, for every \(K>0\),
every sequence \(T=(t_n)\) of positive integers satisfying
\[
 |t_n-s_n|\le K E(n)\qquad(n\ge1)
\]
is strongly subcomplete.
\end{enumerate}
In the divergent case, \(S\) can be chosen so that for every
\(K>0\) and every \(T\) satisfying the bound in
\textup{(\ref{item:robust-reference})}, \(T\) is strongly
complete if and only if the following holds for every prime \(p\).
\begin{equation}\label{eq:prime-condition}
 \#\{n\in\N:p\nmid t_n\}=\infty .
\end{equation}
In the convergent case every positive integer reference sequence
admits an \(O(E(n))\) perturbation that destroys subcompleteness.
\end{theorem}

The growth rate in Theorem~\ref{thm:subexp} is sharp by the
counting argument of Burr and Erd\H{o}s \cite[p.~452]{BE}.
If a nondecreasing sequence \(S\) satisfies
\(a+d\Nzero\subseteq\FS(S)\), there are at most \(2^{n-1}\)
subset sums below \(s_n\), since they use only the first \(n-1\)
indices. Comparing with the terms of \(a+d\Nzero\) gives
\begin{equation}\label{eq:growth-bound}
 s_n\le a+d\,2^{n-1}.
\end{equation}
In particular, \(\limsup_{n\to\infty}s_n^{1/n}\le2\).
Theorem~\ref{thm:subexp} allows error bounds that jump by large
factors. For example, take \(M_1\) large and set
\(M_{j+1}=\lfloor\exp(\sqrt{M_j})\rfloor\). Put \(E(n)=M_1\) for
\(n\le M_1\) and \(E(n)=M_{j+1}\) for \(M_j<n\le M_{j+1}\).
On each of these blocks we have
\[
 \frac{\log E(n)}n\le\frac1{\sqrt{M_j}},
 \qquad
 \sum_{M_j<n\le M_{j+1}}\frac1{E(n)}
 =1-\frac{M_j}{M_{j+1}}\longrightarrow1 .
\]
Thus this bound satisfies both conditions in the positive result.
Proposition~\ref{prop:irregular} gives a bound outside the range
\(\log E(n)=o(n)\) for which the reciprocal series diverges and
every nondecreasing reference sequence has a perturbation that
destroys subcompleteness.

Related work treats several other forms of stability. Burke and
Webb, and later Fang, studied perturbations of subbases defined by
sums of a fixed number of terms \cite{burke-webb,fang-subbasis}.
Fang and Ma--Chen studied completeness of rounded dilations
\((\lfloor\alpha s_n\rfloor)\) \cite{fang-dilation,ma-chen}.
Fan studied strong completeness for exponential sequences with
prescribed polynomial offsets \cite[Theorem~1.5]{fan}.
Conlon, Fox and Pham answered the Ramsey-completeness questions
from Burr and Erd\H{o}s's later paper on finite colorings
\cite{BE-ramsey,conlon-fox-pham}.

\section{Lemmas}

For nonnegative quantities, \(f\ll g\) means \(f\le Cg\) for
a constant \(C\).
The notation \(f\asymp g\) means \(f\ll g\) and \(g\ll f\).
A subscript on \(\ll\) indicates a parameter on which \(C\) may
depend.

A set \(X\subseteq\Nzero\) has \emph{bounded gaps} if some integer
\(G\ge1\) satisfies \(X\cap\ip m{m+G}\ne\varnothing\) for all \(m\ge0\).
It is \emph{thick} if it contains arbitrarily long intervals of
consecutive integers. For sets of integers \(X,Y\), write
\(X+Y=\{x+y:x\in X,\ y\in Y\}\). For sequences with disjoint
index sets, their union keeps every term with its index.

\begin{lemma}\label{lem:gaps}
Suppose an infinite sequence \(R=(r_k)\) of positive integers satisfies
\begin{equation}\label{eq:gap-condition}
 \sup_k\left(r_k-\sum_{i<k}r_i\right)<\infty .
\end{equation}
For each integer \(d\ge1\), the set \(\{u\in\Nzero:du\in\FS(R)\}\)
has bounded gaps, and this holds after any finite deletion from \(R\).
If \(X\subseteq\Nzero\) contains arbitrarily long progressions of step
\(d\), then \(X+\FS(R)\) contains an infinite progression of step \(d\).
\end{lemma}
\begin{proof}
By Burr and Erd\H{o}s \cite[Lemma~3.2]{BE},
\eqref{eq:gap-condition} gives bounded gaps for \(\FS(R)\).
The same applies after deleting a finite set \(F\) of indices,
since for every \(k\notin F\),
\[
 r_k-\sum_{\substack{i<k\\i\notin F}}r_i
 \le r_k-\sum_{i<k}r_i+\sum_{i\in F}r_i .
\]

\smallskip
\noindent\textbf{Representing the recurring residues.}
Fix \(d\ge1\). Let \(a_1,\ldots,a_t\) be the residues that occur
infinitely often in \(R\setminus F\), and let \(H_d\) be the subgroup
they generate in \(\Z/d\Z\). Choose a finite prefix \(P\) of
\(R\setminus F\) containing at least \(d\) terms from each recurring
class and every term in a class occurring only finitely often.
The prefix exists because there are only \(d\) residue classes.
Every element of \(H_d\) is an integer combination of the \(a_i\).
Since \(da_i=0\) in \(\Z/d\Z\), each coefficient can be reduced
modulo \(d\). Hence
\[
 H_d=\left\{\sum_{i=1}^t b_i a_i\ \bmod d:
                 b_i\in\ip0{d-1}\right\}.
\]
Use \(b_i\) distinct indices from class \(a_i\) in \(P\) to
represent the corresponding element of \(H_d\) by a subset sum.

\smallskip
\noindent\textbf{Bounded gaps among the normalized multiples.}
Write \(R_0\) for the tail after \(P\). The finite deletion estimate
gives a gap bound \(G_0\) for \(\FS(R_0)\). For every \(m\in\Nzero\), take
\[
 u\in\FS(R_0)\cap\ip{dm}{dm+G_0}.
\]
Every term of \(R_0\) lies in a recurring residue class because
\(P\) contains all the terms in nonrecurring classes. Hence
\(u\bmod d\in H_d\). Choose \(v\in\FS(P)\) with \(v\equiv-u\pmod d\).
The two sums use disjoint indices, \(0\le v\le\max\FS(P)\), and
\((u+v)/d\) is an integer. Thus
\begin{gather*}
 u+v\in\FS(R\setminus F)\cap d\Z,\\
 m\le\frac{u+v}{d}\le m+\frac{G_0+\max\FS(P)}{d}.
\end{gather*}
The ceiling of \((G_0+\max\FS(P))/d\), increased to at least
one if necessary, is a gap bound independent of \(m\).

\smallskip
\noindent\textbf{Extending a progression of step \(d\).}
Take \(F=\varnothing\). Choose one integer \(L\) at least as large
as the gap bound, and choose a progression \(a+d\ip0L\subseteq X\).
The start \(a\) may depend on \(L\). Keep \(a\) and \(L\) fixed.
For every \(m\ge L\), apply the gap bound to \(\ip{m-L}m\) to
obtain a \(v\) with
\[
 m-L\le v\le m,\qquad dv\in\FS(R).
\]
Hence \(0\le m-v\le L\) and \(a+d(m-v)\in X\). Adding the two
terms gives
\[
 a+dm=(a+d(m-v))+dv\in X+\FS(R).
\]
Thus \((a+dL)+d\Nzero\subseteq X+\FS(R)\). This extension from
bounded gaps and fixed-step progressions is also used by Szemer\'edi
and Vu \cite[proof of Lemma~6.5]{szvu}.
\end{proof}

Cassels gave a completeness criterion for a set \(A\subseteq\N\)
\cite[Theorem~I]{cassels}. It uses a counting condition on \(A\)
and divergence of \(\sum_{n\in A}\dist{n\theta}^2\) for every
nonzero \(\theta\in\T\). Lemma~\ref{lem:criterion} uses the torus
argument of Bergelson and Simmons \cite[Theorem~2.1]{BS}.

\begin{lemma}\label{lem:criterion}
Let \(B_1,B_2,C=(c_j)_{j\ge1}\) be infinite sequences of positive
integers with disjoint indices. Suppose \(B_1\) and \(B_2\) satisfy
\eqref{eq:gap-condition}. Suppose also that for every irrational
\(\vartheta\),
\[
 \sum_j\dist{c_j\vartheta}=\infty .
\]
Then there is an integer \(q\ge1\) and a finite subsequence \(P\)
of \(C\) such that \(\FS(B_1\cup B_2\cup P)\) contains arbitrarily
long arithmetic progressions of step \(q\).
\end{lemma}
\begin{proof}
We use the following consequence of the theorem of Bergelson,
Furstenberg and Weiss \cite[Theorem~I]{BFW}, as stated in
\cite[Lemma~2.12, p.~116, and (2.12), p.~117]{BS}.
\begin{quote}
If \(X_1,X_2\subseteq\N\) have bounded gaps, there are an integer
\(s\ge1\), a thick set \(J\subseteq\N\), a vector
\(\boldsymbol\theta\in\T^s\), and an open set \(U\subseteq\T^s\)
such that \(B=\{n\in\N:n\boldsymbol\theta\in U\}\) satisfies
\(\varnothing\ne J\cap B\subseteq X_1+X_2\).
\end{quote}
The bounded-gaps hypothesis is the syndetic case of
\cite[Lemma~2.12]{BS}, which also allows sets of positive upper
Banach density. Taking \(d=1\) in Lemma~\ref{lem:gaps} shows
that \(X_i=\FS(B_i)\cap\N\) has bounded gaps for \(i=1,2\).
The quoted consequence therefore gives
\begin{equation}\label{eq:bohr-intersection}
 \varnothing\ne J\cap B\subseteq\FS(B_1)+\FS(B_2).
\end{equation}

We use sums from \(C\) to translate the condition
\(n\boldsymbol\theta\in U\). The set \(H\) below records the
points we can approximate using sums from arbitrarily late tails
of \(C\).

We will show that \(H\) contains \(q\boldsymbol\theta\)
for some positive integer \(q\). This puts the images of all
integers in a fixed class modulo \(q\) in one coset of \(H\).
On a coset that meets \(U\), finitely many translates of \(U\)
by sums from \(C\) will then cover the coset.

Write \(\overline{X}\) for the closure of \(X\subseteq\T^s\)
in \(\T^s\). Following \cite[Claims~2.13 and~2.14]{BS}
and \cite[Lemma~2.3]{fan}, put
\[
 H=\bigcap_{N\ge1}\overline{\{m\boldsymbol\theta:
                    m\in\FS((c_j)_{j\ge N})\}} .
\]
The set \(H\) is closed and contains \(0\). For
\(\boldsymbol x=(x_1,\ldots,x_s)\in\T^s\), put
\[
 \lVert\boldsymbol x\rVert_\infty=\max_{1\le i\le s}\dist{x_i}.
\]
Fix \(g_1,g_2\in H\), \(N\ge1\), and \(\varepsilon>0\).
Since \(g_1\in H\), choose a subset sum \(m\) from the
\(N\)-tail with
\[
 \lVert m\boldsymbol\theta-g_1\rVert_\infty<\varepsilon/2.
\]
Choose \(N'\ge N\) past every index used for \(m\).
Since \(g_2\in H\), choose a subset sum \(m'\) from the \(N'\)-tail
with
\[
 \lVert m'\boldsymbol\theta-g_2\rVert_\infty<\varepsilon/2.
\]
The indices of \(m\) and \(m'\) are disjoint, so
\begin{align*}
 m+m'&\in\FS((c_j)_{j\ge N}),\\
 \lVert(m+m')\boldsymbol\theta-(g_1+g_2)\rVert_\infty
 &\le\lVert m\boldsymbol\theta-g_1\rVert_\infty
    +\lVert m'\boldsymbol\theta-g_2\rVert_\infty<\varepsilon .
\end{align*}
This holds for every \(N\) and \(\varepsilon\), so \(g_1+g_2\in H\).

For \(g\in H\), compactness of \(\T^s\) gives an increasing sequence
of positive integers \(n_j\) such that \(n_{j+1}-n_j\ge2\) and
\(n_jg\) converges in \(\T^s\). Hence \(n_{j+1}g-n_jg\to0\).
The spacing gives \(n_{j+1}-n_j-1\ge1\), so the multiple
\((n_{j+1}-n_j-1)g\) belongs to \(H\) by closure under addition.
Moreover,
\[
 (n_{j+1}-n_j-1)g=(n_{j+1}g-n_jg)-g\longrightarrow-g .
\]
Closedness gives \(-g\in H\). Thus \(H\) is a subgroup.

For \(h=(h_1,\ldots,h_s)\in\Z^s\) and
\(\boldsymbol x=(x_1,\ldots,x_s)\in\T^s\), put
\(h\cdot\boldsymbol x=\sum_{j=1}^s h_jx_j\) in \(\T\).
The subgroup of characters trivial on \(H\) is indexed by
\[
 H^\perp=\{h\in\Z^s:h\cdot g=0\text{ for every }g\in H\}.
\]

We show that \(h\cdot\boldsymbol\theta\in\mathbb Q/\Z\) for every
\(h\in H^\perp\). Suppose that for some \(h\in H^\perp\) the class
\(\alpha=h\cdot\boldsymbol\theta\) has an irrational representative.
Choose \(u_j\in[-1/2,1/2]\) to represent \(c_j\alpha\). The
divergence hypothesis gives
\[
 \sum_j|u_j|=\sum_j\dist{c_j\alpha}=\infty .
\]
At least one of the sums over positive and negative terms is
infinite and stays infinite in every tail. Starting at \(N\), take
indices of that
sign in order until their absolute sum first reaches \(1/4\), and
call the resulting set \(F_N\). The last term adds at most \(1/2\).
All terms have the same sign, so
\[
 \frac14\le\left|\sum_{j\in F_N}u_j\right|\le\frac34.
\]
For \(m_N=\sum_{j\in F_N}c_j\), the sum of the \(u_j\) over \(F_N\)
represents \(m_N\alpha\) in \(\T\). Thus \(\dist{m_N\alpha}\ge1/4\).
By compactness, \(m_N\boldsymbol\theta\to g\) along a subsequence
with \(N\to\infty\).

For each fixed \(N_0\), once \(N\ge N_0\) all the indices used in
\(m_N\) belong to the \(N_0\)-tail. Thus \(g\) belongs to every
closure in the definition of \(H\). By continuity of
\(x\mapsto\dist{h\cdot x}\),
\[
 \dist{h\cdot g}\ge\frac14 .
\]
This contradicts \(h\in H^\perp\) and proves the rationality claim.
As a subgroup of \(\Z^s\), \(H^\perp\) has a finite set of
generators \(h^{(1)},\ldots,h^{(t)}\). Let \(q\) be a common denominator
of the values \(h^{(i)}\cdot\boldsymbol\theta\), with \(q=1\) if
\(t=0\).

Since \(H\) is closed, \(\T^s/H\) is a compact Hausdorff
abelian group. Pontryagin duality gives a continuous character
that is nontrivial on any given nonzero coset. Pulling such a
character back to \(\T^s\) gives a character trivial on \(H\),
so it has the form \(\boldsymbol x\mapsto e^{2\pi i h\cdot\boldsymbol x}\)
for some \(h\in H^\perp\).

By the choice of \(q\), each generator \(h^{(i)}\) vanishes on
\(q\boldsymbol\theta\), hence so does every \(h\in H^\perp\).
The coset \(q\boldsymbol\theta+H\) is therefore
zero, which means \(q\boldsymbol\theta\in H\).

\smallskip
\noindent\textbf{Covering one coset.}
Take \(n_0\in J\cap B\). Let \(r\in\ip0{q-1}\) be its
residue modulo \(q\) and put \(V=r\boldsymbol\theta+H\). Then
\[
 u=n_0\boldsymbol\theta\in U,\qquad
 u-r\boldsymbol\theta\in H,\qquad u\in U\cap V .
\]
Fix \(v\in V\). Since \(v-u\in H\), take \(m\in\FS(C)\) with
\(m\boldsymbol\theta\) close enough to \(v-u\) that
\(v-m\boldsymbol\theta\in U\). This is possible because \(U\) is open.
The translates \(m\boldsymbol\theta+U\) cover \(V\), which is compact.
Thus a finite \(D\subseteq\FS(C)\) satisfies
\[
 V\subseteq\bigcup_{m\in D}(m\boldsymbol\theta+U).
\]
\smallskip
\noindent\textbf{Translating within the thick set.}
Set \(b=\max D\) and define
\[
 J_b=\{n>b:\ip{n-b}n\subseteq J\}.
\]
For \(n\in J_b\), every shift \(n-m\) with \(m\in D\) lies in \(J\).
If \(\ip a{a+b+L}\subseteq J\) with \(a\ge1\), then
\(\ip{a+b}{a+b+L}\subseteq J_b\), so \(J_b\) is thick.

If also \(n\equiv r\pmod q\), then \((n-r)\boldsymbol\theta\)
is an integer multiple of \(q\boldsymbol\theta\in H\), so
\(n\boldsymbol\theta\in V\). The finite cover supplies \(m\in D\)
with \(n\boldsymbol\theta\in m\boldsymbol\theta+U\). For this \(m\),
\[
 n-m\in\ip{n-b}n\subseteq J,\qquad
 (n-m)\boldsymbol\theta\in U .
\]
Now \eqref{eq:bohr-intersection} gives \(n-m\in\FS(B_1)+\FS(B_2)\).
Consequently,
\[
 J_b\cap(r+q\Z)\subseteq \FS(B_1)+\FS(B_2)+D .
\]
For each \(m\in D\), choose a finite set of indices \(F_m\) with
\(m=\sum_{j\in F_m}c_j\). Let \(P\) consist of the terms indexed by
\(\bigcup_{m\in D}F_m\). Each \(F_m\) is contained in this union,
so \(D\subseteq\FS(P)\). For any \(L\ge1\), take an interval
\(\ip a{a+q(L+1)-1}\subseteq J_b\). Let \(a'\) be the member of
\(\ip a{a+q-1}\) congruent to \(r\) modulo \(q\). Since
\(a'+Lq\le a+q(L+1)-1\), we have
\[
 a'+q\ip0L
 \subseteq J_b\cap(r+q\Z)
 \subseteq\FS(B_1\cup B_2\cup P).
\]
The step \(q\) and the finite subsequence \(P\) work for every
length \(L+1\), with the start \(a'\) allowed to vary with \(L\).
\end{proof}

\begin{lemma}\label{lem:pairs}
Let \(R\) be an infinite sequence of positive integers satisfying
\eqref{eq:gap-condition}. Suppose disjoint pairs
\((x_j,y_j)\) outside \(R\) have positive differences. If the
subset sums of the differences contain arbitrarily long arithmetic
progressions of a fixed step \(d\in\N\), then the subset sums of
\(R\) together with the pair terms contain an infinite progression
of step \(d\).
\end{lemma}
\begin{proof}
Use Folkman's pairing argument \cite[proof of Lemma~2.1]{folkman}.
Fix \(w+d\ip0L\subseteq\FS((y_j-x_j)_j)\) and let \(J\) be the
union of the finite index sets representing its terms. Adding
\(\sum_{j\in J}x_j\) to each term gives a progression in
\(\FS(A)\), where \(A\) is the sequence of all pair terms.
For each representation, select \(y_j\) at the indices used
for the difference sum and \(x_j\) at the other indices of \(J\).
Thus \(\FS(A)\) has arbitrarily long progressions of step \(d\).
Lemma~\ref{lem:gaps} gives an infinite progression of step \(d\)
in \(\FS(A)+\FS(R)=\FS(A\cup R)\).
\end{proof}

In Section~\ref{sec:subexp}, we verify the hypothesis of
Lemma~\ref{lem:pairs} on the surviving pairs after each finite deletion.

\begin{lemma}\label{lem:block-frequencies}
Let \(E\) be as in Theorem~\ref{thm:subexp}, and suppose that
\(\sum_n1/E(n)=\infty\). Write \(L_k=2^k\).
There is an integer \(k_*\) and, for each \(k\ge k_*\), a list
\((d_{k,a})_{a=1}^{m_k}\) of positive integers, all chosen using
only \(E\), such that
\[
 m_k=o(L_k),\qquad \log\max_{1\le a\le m_k} d_{k,a}=o(L_k).
\]
For every \(K,C>0\) there is an integer \(k_0=k_0(E,K,C)\ge k_*\)
with the following property. For each \(k\ge k_0\), choose any
\(I_k\subseteq\{1,\ldots,m_k\}\) and integers \(v_{k,a}\) for \(a\in I_k\)
satisfying
\[
 m_k-\#I_k\le Ck,\qquad
 |v_{k,a}-d_{k,a}|\le K E(14L_k)\quad(a\in I_k).
\]
Then every \(I_k\) with \(k\ge k_0\) is nonempty, and
\begin{gather*}
 \min_{a\in I_k}v_{k,a}\xrightarrow{k\to\infty}\infty,\\
 \sum_{k\ge k_0}\sum_{a\in I_k}\dist{v_{k,a}\theta}=\infty
 \qquad(\theta\in\mathbb R\setminus\mathbb Q).
\end{gather*}
\end{lemma}

\begin{proof}
First choose the block sizes and scales. The integer \(A_k\) bounds
the error scale \(E(14L_k)\) and is at least \(14L_k\).
We use a slowly growing factor \(h_k\) to set the list size and
the frequency scale.
\[
 m_k=\lfloor L_k/h_k\rfloor,\qquad U_k=h_k A_k .
\]
The list occupies a vanishing fraction of the levels, while the
scale \(U_k\) absorbs any fixed perturbation constant. The choice
of \(h_k\) keeps \(m_k\) large compared with both \(k\) and
\(\log U_{k+1}\), while preserving divergence of \(\sum_k m_k/U_k\).

Next use a probability estimate on a finite grid to choose a list
that works on an entire interval of frequencies. The size of the
list lets us keep a positive proportion of good entries after
deletion. Finally, for an irrational \(\theta\), use the next
denominator of each convergent to locate its frequency interval
and its block. An integral then transfers divergence of
\(\sum_k m_k/U_k\) to a sum indexed by the convergents.
Geometric growth of the denominators then lets us count each
block once.

Set \(\widehat E(n)=\max\{n,E(n)\}\) and
\(A_k=\lceil\widehat E(14L_k)\rceil\).
Since \(1/E(n)\) is nonincreasing, Cauchy's condensation test gives
\(\sum_k L_k/E(L_k)=\infty\). If infinitely many terms are at least
one, the sum of their truncations at one is infinite. Otherwise the
truncation changes only finitely many terms. Thus
\[
 \sum_k\frac{L_k}{\widehat E(L_k)}
 =\sum_k\min\!\left\{1,\frac{L_k}{E(L_k)}\right\}=\infty.
\]
Since \(14L_k\le L_{k+4}\) and
\(\lceil\widehat E(n)\rceil\le2\widehat E(n)\),
\[
 \frac{L_k}{A_k}\ge\frac{1}{32}\frac{L_{k+4}}{\widehat E(L_{k+4})},
 \qquad \sum_k\frac{L_k}{A_k}=\infty.
\]
Since \(\log\widehat E(n)=o(n)\), we have \(\log A_{k+1}=o(L_k)\).
For each integer \(r\ge2\), both inequalities
\[
 \log A_{k+1}\le L_k/r^2,\qquad L_k\ge r^4
\]
hold for all large \(k\). Choose \(k_2\) so that they hold for
\(r=2\) and every \(k\ge k_2\). Once \(k_r\) is fixed, the
divergence of \(\sum_k L_k/A_k\) gives an integer \(b_r>k_r\)
such that
\[
 \sum_{k=k_r}^{b_r-1}\frac{L_k}{A_k}\ge r^2.
\]
Choose \(c_{r+1}\) so that both inequalities with \(r\) replaced
by \(r+1\) hold for every \(k\ge c_{r+1}\). Set
\[
 k_{r+1}=\max\{b_r,c_{r+1}\}.
\]
Then \(k_{r+1}>k_r\), and both inequalities for \(r+1\) hold for
every \(k\ge k_{r+1}\). Since \(b_r\le k_{r+1}\) and the
summands are nonnegative,
\[
 \sum_{k=k_r}^{k_{r+1}-1}\frac{L_k}{A_k}
 \ge \sum_{k=k_r}^{b_r-1}\frac{L_k}{A_k}\ge r^2.
\]

Put \(h_k=r\) for \(k_r\le k<k_{r+1}\). For every \(r\ge2\),
we have \(h_k\ge r\) for \(k\ge k_r\), so \(h_k\to\infty\).
The value stays constant within each block and increases by one
at the next endpoint. Hence \(h_{k+1}\le h_k+1\).
On the block with \(h_k=r\), the two bounds give
\[
 h_k=r\le L_k^{1/4},\qquad
 \frac{h_k\log A_{k+1}}{L_k}
 \le r\cdot\frac1{r^2}=\frac1{h_k}.
\]
The contribution of this block to the weighted sum is
\[
 \sum_{k=k_r}^{k_{r+1}-1}\frac{L_k}{h_k^2 A_k}
 =\frac1{r^2}\sum_{k=k_r}^{k_{r+1}-1}\frac{L_k}{A_k}\ge1.
\]
Summing over \(r\ge2\) gives \(\sum_{k\ge k_2} L_k/(h_k^2 A_k)=\infty\).
For \(k\ge k_2\), take \(m_k=\lfloor L_k/h_k\rfloor\) and
\(U_k=h_k A_k\). Sums involving these sequences start at \(k_2\).
For large \(k\), \(L_k/(2h_k)\le m_k\le L_k/h_k\).
It follows that \(m_k=o(L_k)\) and \(k=o(m_k)\). Also,
\begin{align*}
 \frac{\log U_{k+1}}{m_k}
 &\le \frac{2h_k\log A_{k+1}}{L_k}
     +\frac{2h_k\log h_{k+1}}{L_k}
 \longrightarrow0,\\
 \frac{m_k}{U_k}&\ge\frac{L_k}{2h_k^2 A_k}.
\end{align*}
The second term in the first bound tends to zero because
\(h_k\le L_k^{1/4}\) and \(h_{k+1}\le h_k+1\).
Finally, \(L_{k+1}/h_{k+1}\ge(4/3)L_k/h_k\), so a geometric sum
gives \(\sum_{j\le k}m_j\le4L_k/h_k\ll m_k\).
The four scale estimates are
\begin{equation}\label{eq:block-scales}
 \begin{gathered}
  m_k=o(L_k),\qquad k=o(m_k),\\
  \log U_{k+1}=o(m_k),\qquad \sum_k\frac{m_k}{U_k}=\infty .
 \end{gathered}
\end{equation}
We will also use the prefix estimate
\[
 \sum_{j\le k}m_j\ll m_k.
\]
The sequences \(h_k\) and \(A_k\) are nondecreasing, so \(U_k\) is
nondecreasing. For a continued-fraction convergent whose next
denominator is \(Q\), the absolute approximation error after
multiplication by the current denominator lies between
\(1/(2Q)\) and \(1/Q\). Accordingly, we use the frequency interval
\[
 \mathcal A_k=\left[\frac1{16U_{k+1}},\frac1{8U_k}\right]
\]
for convergents with \(8U_k\le Q<8U_{k+1}\).

Fix \(k\) and write \(U=U_{k+1}\). Choose \(m_k\) integers
independently and uniformly from \(\ip{256U}{512U-1}\).
Write \(\Pr\) and \(\mathbb E\) for probability and expectation
with respect to these draws.

Fix \(\alpha\in\mathcal A_k\). As a draw \(d\) ranges over the
\(256U\) possible integers, the products \(\alpha d\) run through
the grid
\[
 \alpha\Z\cap[256U\alpha,512U\alpha).
\]
The interval has length at least \(16\) even at the smallest
frequency in \(\mathcal A_k\). It contains at least
\(256U\alpha-2\) full intervals \([m,m+1)\) with \(m\in\Z\).

Within each full interval, the points in \([m+1/4,m+3/4]\) are
at distance at least \(1/4\) from the nearest integer. The grid
spacing is \(\alpha\), so this middle interval contains at least
\(1/(2\alpha)-1\) grid points.
The middle intervals are disjoint and each grid point gives
a different draw.
Since \(\alpha\in\mathcal A_k\) and \(U_k\ge1\), we have
\[
 256U\alpha\ge16,\qquad \alpha\le\frac18 .
\]
Thus
\[
 1-\frac{2}{256U\alpha}\ge1-\frac2{16}=\frac78,\qquad
 \frac12-\alpha\ge\frac12-\frac18=\frac38 .
\]
Multiplying the two counts and dividing by \(256U\) gives
\begin{align*}
 \Pr(\dist{\alpha d}\ge1/4)
 &\ge\frac{(256U\alpha-2)(1/(2\alpha)-1)}{256U}\\
 &=\left(1-\frac{2}{256U\alpha}\right)
   \left(\frac12-\alpha\right)\\
 &\ge\frac78\cdot\frac38>\frac14 .
\end{align*}
Let \(X_\alpha\) count the draws with \(\dist{\alpha d}\ge1/4\).
Write \(p_\alpha\) for the probability of success in one draw
and \(\mu_\alpha=m_kp_\alpha\ge m_k/4\). Independence gives
\[
 \mathbb E(2^{-X_\alpha})
 =(1-p_\alpha/2)^{m_k}\le e^{-\mu_\alpha/2}.
\]
Since \(m_k/8\le\mu_\alpha/2\), we have
\[
 X_\alpha<m_k/8
 \quad\Longrightarrow\quad
 2^{-X_\alpha}\ge2^{-\mu_\alpha/2}.
\]
Markov's inequality applied to \(2^{-X_\alpha}\) gives
\begin{align*}
 \Pr(X_\alpha<m_k/8)
 &\le\Pr(2^{-X_\alpha}\ge2^{-\mu_\alpha/2})\\
 &\le2^{\mu_\alpha/2}\mathbb E(2^{-X_\alpha})
 \le e^{-(1-\log 2)\mu_\alpha/2}\\
 &\le e^{-\mu_\alpha/8}\le e^{-m_k/32}.
\end{align*}
The last line uses \(\log 2<3/4\) and \(\mu_\alpha\ge m_k/4\).

To pass from one frequency to all frequencies, use a net with
spacing \(1/(8192U)\). Since every draw is smaller than \(512U\),
moving a frequency by one such spacing changes its product with
any draw by less than \(1/16\).

Starting at the left endpoint of \(\mathcal A_k\), take points
at this spacing until the next point would lie outside the
interval, then include the right endpoint. Call the resulting
set \(\mathcal N_k\). Every point of \(\mathcal A_k\) lies within
one grid spacing of some point of \(\mathcal N_k\). Since the
interval has length at most one,
\[
 \#\mathcal N_k\le8192U+2.
\]
By the union bound and \eqref{eq:block-scales},
\[
 \Pr\bigl(X_\beta<m_k/8\text{ for some }\beta\in\mathcal N_k\bigr)
 \le \#\mathcal N_k\,e^{-m_k/32}=o(1).
\]
For every sufficiently large \(k\), the bound is less than one.
Thus some list works at every net point at once. Fix one such
list \((d_{k,a})_{a=1}^{m_k}\) in each block \(k\ge k_*\),
where \(k_*\) depends only on \(E\). The scale and prefix
estimates still hold on any tail of these blocks.
For \(\alpha\in\mathcal A_k\), take \(\beta\in\mathcal N_k\) with
\(|\alpha-\beta|\le1/(8192U)\). Since \(0<d_{k,a}<512U\),
\[
 |\alpha-\beta|d_{k,a}
 \le \frac{d_{k,a}}{8192U}
 <\frac{512U}{8192U}=\frac1{16}.
\]
Whenever \(\dist{\beta d_{k,a}}\ge1/4\), the triangle inequality gives
\[
 \dist{\alpha d_{k,a}}
 \ge \dist{\beta d_{k,a}}-|\alpha-\beta|d_{k,a}
 >\frac14-\frac1{16}=\frac3{16}.
\]
Thus at least \(m_k/8\) indices satisfy
\(\dist{\alpha d_{k,a}}\ge3/16\).

Now fix \(K,C>0\). Since \(h_k\to\infty\) and \(k=o(m_k)\),
we may choose \(k_0=k_0(E,K,C)\ge k_*\) such that for all \(k\ge k_0\),
\[
 \frac{K}{8h_k}\le\frac1{16},\qquad Ck\le\frac{m_k}{16}.
\]
For \(k\ge k_0\), \(a\in I_k\), and \(\alpha\in\mathcal A_k\), we
therefore have
\[
 |\alpha(v_{k,a}-d_{k,a})|
 \le \frac{K E(14L_k)}{8U_k}\le\frac{K}{8h_k}.
\]
Thus each retained index with \(\dist{\alpha d_{k,a}}\ge3/16\)
satisfies \(\dist{\alpha v_{k,a}}\ge1/8\). The deletion bound
\(m_k-\#I_k\le Ck\le m_k/16\) also gives \(I_k\ne\varnothing\).
Therefore, for every \(\alpha\in\mathcal A_k\),
\[
 \#\{a\in I_k:\dist{\alpha v_{k,a}}\ge1/8\}
 \ge \frac{m_k}{8}-(m_k-\#I_k)
 \ge\frac{m_k}{16}.
\]
Finally,
\[
 v_{k,a}\ge256U_{k+1}-K E(14L_k)
 \ge (256h_k-K) E(14L_k)\longrightarrow\infty
\]
uniformly in \(a\in I_k\). The inequality \(d_{k,a}<512U_{k+1}\)
and \(\log U_{k+1}=o(m_k)\) give \(\log\max_a d_{k,a}=o(L_k)\).

Fix an irrational \(\theta\). For its convergents \(p_i/q_i\), put
\(Q_i=q_{i+1}\) and \(\alpha_i=|q_i\theta-p_i|\).
The continued-fraction bounds \cite{khinchin} give
\[
 \frac{1}{q_i(q_i+Q_i)}
 <\left|\theta-\frac{p_i}{q_i}\right|
 <\frac1{q_iQ_i}.
\]
Since \(q_i\le Q_i\), we have \(q_i+Q_i\le2Q_i\). Multiplying the
continued-fraction bounds by \(q_i\) gives
\[
 \frac1{2Q_i}\le\frac1{q_i+Q_i}<\alpha_i<\frac1{Q_i}.
\]
The recurrence for the denominators gives
\[
 q_{i+2}\ge q_{i+1}+q_i\ge2q_i.
\]

For large \(i\), let \(\kappa_i\) be the largest \(k\ge k_0\)
with \(8U_k\le Q_i\). This maximum exists since both \(Q_i\)
and \(U_k\) tend to infinity, and \(\kappa_i\to\infty\).
By maximality,
\[
 8U_{\kappa_i}\le Q_i<8U_{\kappa_i+1}.
\]
The bounds on \(\alpha_i\) now give
\[
 \alpha_i>\frac1{2Q_i}>\frac1{16U_{\kappa_i+1}},
 \qquad
 \alpha_i<\frac1{Q_i}\le\frac1{8U_{\kappa_i}}.
\]
Thus \(\alpha_i\in\mathcal A_{\kappa_i}\). For an integer \(v\), take
an integer \(b\) with \(|v\theta-b|=\dist{v\theta}\). Since
\(p_i v\) and \(q_i b\) are integers,
\begin{align*}
 \dist{\alpha_i v}
 &=\dist{(q_i\theta-p_i)v}
 =\dist{q_i v\theta}\\
 &\le |q_i v\theta-q_i b|=q_i\dist{v\theta}.
\end{align*}
At least \(m_{\kappa_i}/16\) retained indices \(a\) satisfy
\(\dist{\alpha_i v_{\kappa_i,a}}\ge1/8\). For each of them the last
bound gives \(\dist{v_{\kappa_i,a}\theta}\ge1/(8q_i)\). Therefore
\begin{equation}\label{eq:block-lower}
 \sum_{a\in I_{\kappa_i}}\dist{v_{\kappa_i,a}\theta}
 \ge \frac{m_{\kappa_i}}{16}\cdot\frac1{8q_i}
 =\frac{m_{\kappa_i}}{128q_i}.
\end{equation}

Put \(M(t)=\sum_{k\ge k_0,\,8U_k\le t}m_k\). The contribution
of block \(k\) begins at \(8U_k\), so termwise integration of
these nonnegative contributions gives
\[
 \int_0^\infty\frac{M(t)}{t^2}\,dt
 =\sum_{k\ge k_0}m_k\int_{8U_k}^\infty\frac{dt}{t^2}
 =\sum_{k\ge k_0}\frac{m_k}{8U_k}=\infty
\]
by \eqref{eq:block-scales}. On \([q_i,Q_i]\), monotonicity gives
\(M(t)\le M(Q_i)\). The blocks contributing to \(M(Q_i)\) are
exactly those with \(k_0\le k\le\kappa_i\). Hence
\begin{align*}
 \int_{q_i}^{Q_i}\frac{M(t)}{t^2}\,dt
 &\le M(Q_i)\left(\frac1{q_i}-\frac1{Q_i}\right)\\
 &\le \frac{1}{q_i}\sum_{k_0\le k\le \kappa_i}m_k
 \le C_1\frac{m_{\kappa_i}}{q_i},
\end{align*}
where the last inequality uses the prefix estimate
with \(C_1\) independent of \(i\).
Take \(i_0\) large enough that \(\kappa_i\) and the preceding estimates
are valid for every \(i\ge i_0\).
Since \(Q_i=q_{i+1}\), the intervals \([q_i,Q_i]\) meet only at
endpoints and together cover \([q_{i_0},q_{s+1}]\). Thus
\begin{align*}
 \int_{q_{i_0}}^{q_{s+1}}\frac{M(t)}{t^2}\,dt
 &=\sum_{i=i_0}^{s}\int_{q_i}^{Q_i}\frac{M(t)}{t^2}\,dt\\
 &\le C_1\sum_{i=i_0}^{s}\frac{m_{\kappa_i}}{q_i},
\end{align*}
The integral up to \(q_{i_0}\) is finite. Its integrand vanishes
for \(0<t<8U_{k_0}\), and only finitely many blocks contribute
on any bounded interval because \(U_k\to\infty\). The full
integral is infinite and \(q_{s+1}\to\infty\). Hence the left side tends
to infinity, and the partial sums on the right are unbounded.
Thus \(\sum_{i\ge i_0}m_{\kappa_i}/q_i=\infty\).

For each block used, let \(i(k)\) be the first \(i\ge i_0\)
with \(\kappa_i=k\).
By \(q_{i+2}\ge2q_i\) and monotonicity,
\[
 q_{i(k)+2t+1}\ge q_{i(k)+2t}\ge 2^tq_{i(k)}
 \qquad(t\ge0).
\]
Summing over these pairs of consecutive denominators gives
\[
 \sum_{\substack{i\ge i_0\\ \kappa_i=k}}\frac1{q_i}
 \le\frac{2}{q_{i(k)}}\sum_{t\ge0}2^{-t}
 =\frac4{q_{i(k)}} .
\]
Grouping the convergents by \(\kappa_i\) now gives
\begin{align*}
 \infty=\sum_{i\ge i_0}\frac{m_{\kappa_i}}{q_i}
 &=\sum_{k\ {\rm used}}m_k\sum_{\substack{i\ge i_0\\ \kappa_i=k}}\frac1{q_i}\\
 &\le4\sum_{k\ {\rm used}}\frac{m_k}{q_{i(k)}} .
\end{align*}
The blocks at \(i(k)\) are distinct. Summing
\eqref{eq:block-lower} over these blocks gives
\[
 \sum_{k\ge k_0}\sum_{a\in I_k}\dist{v_{k,a}\theta}
 \ge \frac1{128}\sum_{k\ {\rm used}}\frac{m_k}{q_{i(k)}}=\infty .
\]
\end{proof}

\section{Proof of Theorem~\ref{thm:subexp}}\label{sec:subexp}

\begin{proof}
\textbf{Case 1.} \(\sum_n1/E(n)=\infty\). For each level \(\ell\ge1\),
the reference sequence will contain the term
\[
 b_\ell=2^\ell+\lfloor(3/2)^\ell\rfloor.
\]
The powers of \(2\) determine the growth rate and leave room for
the pairs. For the powers of \(2\) alone, each term exceeds the
sum of its predecessors by \(2\). The correction
\(\lfloor(3/2)^\ell\rfloor\) eventually reverses that inequality by
enough to absorb the perturbation. The pairs supply the differences
used in Lemma~\ref{lem:pairs}.

Put \(L_k=2^k\). Lemma~\ref{lem:block-frequencies} gives integers \(d_{k,a}\)
(\(1\le a\le m_k\)) with
\[
 \frac{m_k}{L_k}\longrightarrow0,\qquad
 \frac{\log\max_a d_{k,a}}{L_k}\longrightarrow0.
\]
For all large \(k\), \(m_k\le L_k\). Assign \(d_{k,a}\) to level
\(\ell=L_k+a-1\). Indeed,
\[
 L_k\le L_k+a-1\le L_k+m_k-1<2L_k.
\]
There is at most one such difference at each level. We call these
the block differences. For the finitely many \(k\) for which no
such list is used, put \(m_k=0\).

Lemma~\ref{lem:criterion} needs bounded gaps for the sums of
\(B_1\) and \(B_2\). We use two auxiliary families of differences
to meet this condition. Put \(\rho=6/5\). For each fixed integer
\(r\ge1\),
\[
 \frac{\log E(7rj)}{j}
 =7r\,\frac{\log E(7rj)}{7rj}\longrightarrow0.
\]
Choose strictly increasing thresholds \(J_r\) so that
\[
 \frac{\log E(7rj)}{j}\le\frac1r\qquad(j\ge J_r).
\]
For \(J_r\le j<J_{r+1}\), put \(w_j=r\). Omit auxiliary pairs
for \(j<J_1\) and put \(\ell_j=jw_j\) for \(j\ge J_1\).

Since \(w_{j+1}\ge w_j\ge1\), the levels satisfy
\[
 \ell_{j+1}\ge\ell_j+w_j>\ell_j .
\]
Moreover,
\begin{equation}\label{eq:aux-levels}
 \begin{aligned}
  \frac{j}{\ell_j}&=\frac1{w_j}\longrightarrow0,\\
  \frac{\log E(7\ell_j)}{j}&\le\frac1{w_j}\longrightarrow0.
 \end{aligned}
\end{equation}
Assign two differences equal to \(\lceil\rho^j\rceil\) at
\(\ell_j\), one for each auxiliary sequence. In \eqref{eq:aux-levels},
the first limit makes these pairs sparse among the levels. The
second makes the perturbation at level \(\ell_j\) small relative to
\(\rho^j\).

Write \(D_{\ell,1},\ldots,D_{\ell,p_\ell}\) for all differences
assigned at level \(\ell\). There is at most one block difference
and there are at most two auxiliary differences, so \(p_\ell\le3\).
Starting at \(y_{\ell,0}=b_\ell\), place the pairs successively by
\[
 x_{\ell,t}=y_{\ell,t-1}+1,\qquad
 y_{\ell,t}=x_{\ell,t}+D_{\ell,t}\qquad(1\le t\le p_\ell).
\]
For a block difference at level \(\ell\) we have \(L_k\le\ell\).
Thus \(\log d_{k,a}/\ell\to0\) uniformly in \(a\).
For an auxiliary difference at level \(\ell_j\),
\[
 \frac{\log\lceil\rho^j\rceil}{\ell_j}
 =\frac{j\log\rho+O(1)}{\ell_j}\longrightarrow0
\]
by \eqref{eq:aux-levels}. There are at most three differences at
each level. Hence, for every sufficiently large \(\ell\),
each \(D_{\ell,t}\le 2^{\ell/2}\). The width of the pairs and the
gap between the base terms satisfy
\begin{align*}
 y_{\ell,p_\ell}-b_\ell
   &=\sum_{t=1}^{p_\ell}(1+D_{\ell,t})
     \le 3(1+2^{\ell/2})=o(2^\ell),\\
 b_{\ell+1}-b_\ell
   &=2^\ell+\lfloor(3/2)^{\ell+1}\rfloor-\lfloor(3/2)^\ell\rfloor\\
   &\ge 2^\ell .
\end{align*}
Thus \(b_\ell<x_{\ell,1}<y_{\ell,1}<\cdots<y_{\ell,p_\ell}<b_{\ell+1}\)
whenever \(p_\ell>0\) and \(\ell\) is large enough. Omit pairs at
the finitely many levels where this fails. List the base terms
and all remaining pair terms in increasing order as \(S=(s_n)\).

Let \(P_\ell\) be the number of pairs through level \(\ell\), and
write \(A_\ell=\#\{j\ge J_1:\ell_j\le\ell\}\). If
\(L_k\le\ell<2L_k\), then
\[
 P_\ell\le\sum_{i\le k}m_i+2A_\ell .
\]
For every \(\varepsilon>0\) there is \(k_0\) such that
\(m_i\le\varepsilon 2^i\) for \(i\ge k_0\). Hence
\[
 \frac1{2^k}\sum_{i\le k}m_i
 \le\frac1{2^k}\sum_{i<k_0}m_i+2\varepsilon .
\]
Let \(k\to\infty\) and then \(\varepsilon\to0\). This gives
\(\sum_{i\le k}m_i=o(2^k)\). For large \(\ell\), let \(j(\ell)\)
be the largest \(j\) with \(\ell_j\le\ell\). Since the levels
\(\ell_j\) are strictly increasing, \(A_\ell=j(\ell)-J_1+1\le j(\ell)\).
Thus
\[
 \frac{A_\ell}{\ell}\le\frac{A_\ell}{\ell_{j(\ell)}}
 \le\frac{j(\ell)}{\ell_{j(\ell)}} .
\]
As \(\ell\to\infty\), we have \(j(\ell)\to\infty\), so the last
ratio tends to zero by \eqref{eq:aux-levels}.
Since \(L_k\le\ell\), these bounds give \(P_\ell=o(\ell)\).

Through level \(\ell\) there are \(\ell\) base terms and \(2P_\ell\)
pair terms. A term \(s_n\) at level \(\ell\) therefore satisfies
\begin{align*}
 \ell\le n&\le \ell+2P_\ell=\ell+o(\ell),\\
 2^\ell\le b_\ell\le s_n&<b_{\ell+1}\le 2^{\ell+2}.
\end{align*}
Taking logarithms and using \(n/\ell\to1\) gives
\[
 \frac{\log_2 s_n}{n}
 =\frac{\ell+O(1)}{\ell+o(\ell)}\longrightarrow1,
 \qquad s_n^{1/n}\longrightarrow2 .
\]
Since there are at most three pairs per level, the index \(n\)
of any term at level \(\ell\) satisfies
\begin{equation}\label{eq:index-bound}
 n\le7\ell .
\end{equation}
The lists of block differences and the auxiliary levels depend only
on \(E\), so the same \(S\) works for every perturbation constant \(K\).

Fix a perturbation \(T=(t_n)\) with \(|t_n-s_n|\le K E(n)\), and
let \(F\) be a finite set of original indices \(n\) to delete.
Each term of \(T\) keeps the level of \(s_n\). Write \(n_\ell\)
for the original index of \(b_\ell\). The perturbed base term
and its error satisfy
\[
 r_\ell=t_{n_\ell}=b_\ell+e_\ell,\qquad
 |e_\ell|\le K E(7\ell),
\]
where the bound uses \eqref{eq:index-bound} and monotonicity of \(E\).

Write \(\gamma=3/2\) and \(\eta_i=\lfloor\gamma^i\rfloor-\gamma^i\).
For \(\ell\ge1\), the two geometric sums give
\begin{align*}
 \sum_{i=1}^{\ell-1}2^i &=2^\ell-2,\\
 \sum_{i=1}^{\ell-1}\gamma^i
 &=\frac{\gamma^\ell-\gamma}{\gamma-1}
 =\frac{\gamma^\ell-3/2}{1/2}
 =2\gamma^\ell-3 .
\end{align*}
In particular,
\[
 \gamma^\ell-\sum_{i<\ell}\gamma^i
 =\gamma^\ell-(2\gamma^\ell-3)
 =3-\gamma^\ell.
\]
The contribution from the powers of \(2\) is \(2\). Adding the
two contributions and the rounding errors gives
\begin{align*}
 b_\ell-\sum_{i<\ell}b_i
 &=2+(3-\gamma^\ell)+\eta_\ell-\sum_{i<\ell}\eta_i\\
 &=5-\gamma^\ell+\eta_\ell-\sum_{i<\ell}\eta_i .
\end{align*}
Since \(|\eta_i|<1\), the absolute value of
\(\eta_\ell-\sum_{i<\ell}\eta_i\) is at most \(\ell\).
Thus \(b_\ell-\sum_{i<\ell}b_i=-\gamma^\ell+O(\ell)\).
Also
\[
 \left|e_\ell-\sum_{i<\ell}e_i\right|
 \le K\sum_{i\le\ell}E(7i)\le K\ell E(7\ell).
\]
Since \(\log(\ell E(7\ell))=o(\ell)\) and \(\gamma>1\),
we have \(\ell E(7\ell)=o(\gamma^\ell)\). Thus
\begin{align*}
 r_\ell-\sum_{i<\ell}r_i
 &=-\gamma^\ell+O(\ell)+O\bigl(\ell E(7\ell)\bigr)\\
 &=-(1+o(1))\gamma^\ell\longrightarrow-\infty .
\end{align*}
In particular the sequence of all \(r_\ell\) satisfies
\eqref{eq:gap-condition}. Let \(R\) consist of the terms \(r_\ell\)
with \(n_\ell\notin F\). We list these terms in order of level
and keep their original indices \(n_\ell\). The deletion estimate in
Lemma~\ref{lem:gaps} gives \eqref{eq:gap-condition} for \(R\).

Discard each pair that uses an index in \(F\). If its original
indices are \(i<j\) at level \(\ell\), the change in its difference
is bounded by
\[
 |(t_j-t_i)-(s_j-s_i)|
 \le K(E(i)+E(j))\le 2K E(7\ell)
\]
by \eqref{eq:index-bound}. Denote the perturbed block differences
by \(v_{k,a}\). Denote those in auxiliary family \(h\) by
\(z_j^{(h)}\), where \(1\le h\le2\) and \(j\) is the index of
the level \(\ell_j\). The block pairs lie at levels \(\ell<2L_k\),
so their indices satisfy \(n\le7\ell<14L_k\). Thus
\begin{align}
 |v_{k,a}-d_{k,a}|
 &\le 2K E(14L_k), \label{eq:block-error}\\
 |z_j^{(h)}-\rho^j|
 &\le 1+2K E(7\ell_j). \label{eq:aux-error}
\end{align}
The second limit in \eqref{eq:aux-levels} gives
\(\log E(7\ell_j)=o(j)\), so the right side of
\eqref{eq:aux-error} is \(o(\rho^j)\). In particular
\begin{equation}\label{eq:aux-asymptotic}
 z_j^{(h)}=(1+o(1))\rho^j.
\end{equation}

Let \(I_k^0\) be the set of indices \(a\) left in block \(k\)
after forming \(S\) and discarding pairs that meet \(F\).
These two steps remove only finitely many block pairs in total,
so there is a constant \(C_0>0\) such that
\[
 m_k-\#I_k^0\le C_0 k.
\]
The error bound \eqref{eq:block-error} lets us apply
Lemma~\ref{lem:block-frequencies} with constants \(2K\) and \(C_0\).
It gives
\[
 \min_{a\in I_k^0}v_{k,a}\xrightarrow{k\to\infty}\infty .
\]
The auxiliary differences also tend to infinity by
\eqref{eq:aux-asymptotic}. We therefore discard only finitely
many more pairs whose perturbed differences are nonpositive.

The width estimate accounts for the omissions when forming \(S\).
Deleting \(F\) affects at most \(\#F\) more pairs, since the pairs
are disjoint. Together with the nonpositive differences just
discarded, these omissions add a bounded number to the deletion
count in each block. Every sufficiently late index in each
auxiliary family is still present. The base sequence \(R\)
retains \eqref{eq:gap-condition} by Lemma~\ref{lem:gaps}.

Number the original pairs in \(S\) by level and then by their
order within each level. A surviving pair keeps its original
number \(\nu\). If its original indices are \(i<j\), its
perturbed endpoints and difference are given by
\[
 \tilde x_\nu=t_i,\qquad \tilde y_\nu=t_j,\qquad
 \tilde y_\nu-\tilde x_\nu=t_j-t_i.
\]

Let \(\mathcal V\) be the set of pair numbers reserved for
residue classes. We use the other surviving pairs for difference
sums. Suppose that \(\mathcal V\) has the following two properties.
\begin{enumerate}
\item At most \(O(k)\) pairs are reserved in block \(k\).
\item If \(i<j\) are successive reserved indices in an auxiliary
family, then \(j-i\ge3\).
\end{enumerate}

Let \(\mathcal I_h\) be the available indices in auxiliary family
\(h\). Before reserving pairs, we discard only finitely many indices.
For large \(j\in\mathcal I_h\), all three positions
\(j-3,j-2,j-1\) were present before reservation. At most one
can be reserved, since any two differ by at most two.

Choose two remaining indices \(i_1<i_2\). Then
\[
 i_1,i_2\in\mathcal I_h\cap\{j-3,j-2,j-1\},
 \qquad i_1\ge j-3,\qquad i_2\ge j-2.
\]
By \eqref{eq:aux-asymptotic},
\begin{align*}
 \frac{\sum_{i<j,\,i\in\mathcal I_h} z_i^{(h)}}{z_j^{(h)}}
 &\ge \frac{z_{i_1}^{(h)}+z_{i_2}^{(h)}}{z_j^{(h)}}\\
 &=(1+o(1))\bigl(\rho^{i_1-j}+\rho^{i_2-j}\bigr)\\
 &\ge (1+o(1))\bigl(\rho^{-3}+\rho^{-2}\bigr).
\end{align*}
In particular,
\[
 \liminf_{\substack{j\to\infty\\j\in\mathcal I_h}}
 \frac{\sum_{i<j,\,i\in\mathcal I_h}z_i^{(h)}}{z_j^{(h)}}
 \ge \rho^{-2}+\rho^{-3}=\frac{275}{216}>1 .
\]
The reason for choosing \(\rho=6/5\) is that even the two smallest
of the three preceding powers, \(\rho^{j-3}\) and \(\rho^{j-2}\),
have sum greater than \(\rho^j\) by a fixed factor. The strict bound above absorbs the relative
errors in \eqref{eq:aux-asymptotic}. Thus every large retained
term is smaller than the sum of its predecessors. Each family
satisfies \eqref{eq:gap-condition} in its index order.

Use the two auxiliary families as \(B_1,B_2\).
Let \(I_k\) be the block indices left after all deletions and
reservations. The first property of \(\mathcal V\) and the finite
deletions give
\[
 m_k-\#I_k=O(k).
\]

Let \(C=(c_s)\) consist of the differences \(v_{k,a}\) with
\(a\in I_k\), listed by \(k\) and then by \(a\).
Apply Lemma~\ref{lem:block-frequencies} using this deletion bound
and the error constant \(2K\) from \eqref{eq:block-error}.
Divergence on the tail given by the lemma implies that for each
irrational \(\theta\),
\[
 \sum_s\dist{c_s\theta}
 =\sum_k\sum_{a\in I_k}\dist{v_{k,a}\theta}=\infty .
\]
The sequences \(B_1,B_2,C\) use disjoint pairs.
We have verified \eqref{eq:gap-condition} for \(B_1,B_2\)
and the divergence condition for \(C\).

Let \(\Delta_{\mathcal V}\) be their union, the sequence of
all surviving differences outside \(\mathcal V\).
Lemma~\ref{lem:criterion} gives a step \(d_{\mathcal V}\ge1\) and a
finite subsequence \(P_0\) of \(C\) such that
\(\FS(B_1\cup B_2\cup P_0)\) contains arbitrarily long progressions
of that step. Since \(B_1\cup B_2\cup P_0\) is a subsequence of
\(\Delta_{\mathcal V}\), for each \(L\ge1\) there is a \(w\ge0\) with
\begin{equation}\label{eq:diff-progression}
 w+d_{\mathcal V}\ip0L
 \subseteq\FS(\Delta_{\mathcal V}).
\end{equation}
The step \(d_{\mathcal V}\) is fixed once \(T\), \(F\), and
\(\mathcal V\) are given. The first term may vary with \(L\).

Take \(\mathcal V=\varnothing\). The pairs for
\(\Delta_{\varnothing}\) use neither base indices nor indices in \(F\).
By \eqref{eq:gap-condition} for \(R\) and
\eqref{eq:diff-progression} for \(\Delta_{\varnothing}\),
Lemma~\ref{lem:pairs} gives an integer \(a_0\ge0\) such that
\[
 a_0+d_{\varnothing}\Nzero\subseteq\FS(T\setminus F).
\]
Since \(F\) was arbitrary, \(T\) is strongly subcomplete.

\smallskip
\noindent\textbf{Case 1.1.} \(T\) satisfies \eqref{eq:prime-condition}.
The choices are made in the following order.
\begin{enumerate}
\item Start with the fixed deletion set \(F\), the base sequence
\(R\), and the surviving pairs in \(T\setminus F\).
\item Choose the reserved pairs \(\mathcal V\) using the primes.
Write \(Q\) and \(U\) for the terms of the reserved and unreserved
pairs, respectively. The unreserved differences form
\(\Delta_{\mathcal V}\).
\item Apply Lemma~\ref{lem:criterion} as in
\eqref{eq:diff-progression} to obtain a fixed step
\(d=d_{\mathcal V}\) for arbitrarily long progressions in
\(\FS(\Delta_{\mathcal V})\).
\item With \(d\) fixed, choose a finite subsequence \(P\) of \(R\cup Q\)
whose subset sums meet every residue class modulo \(d\).
Its indices come from the base sequence and the reserved pairs,
so removing them leaves \(U\) intact.
\item Let \(F'\) be the index set of \(P\) and put \(R'=R\setminus F'\).
Apply Lemma~\ref{lem:pairs} to \(R'\) and the unreserved pairs to
obtain an infinite progression of step \(d\). Add the subset sums
of \(P\) to cover all sufficiently large integers.
\end{enumerate}
The step depends on the unreserved pairs, so the reservation
takes account of all primes before we determine \(d\).
For each prime \(p\), set
\begin{align*}
 D_p&=\{\nu\text{ surviving}:p\nmid\tilde x_\nu
                             \text{ or }p\nmid\tilde y_\nu\},\\
 \mathcal P&=\{p\text{ prime}:\#D_p=\infty\}.
\end{align*}
If \(\mathcal P=\varnothing\), take \(\mathcal V=\varnothing\).
Otherwise take a list \((p_m)_{m\ge1}\) from \(\mathcal P\) in which
every prime of \(\mathcal P\) occurs infinitely often. Set \(\nu_0=0\).
At stage \(m\), choose
\[
 \nu_m\in D_{p_m},\qquad
 \nu_m\ge\max\{2^m,\nu_{m-1}+1\}.
\]
If the pair is from auxiliary family \(h\), write \(j_m\) for
its index within that family. If \(j'\) is the last index already
reserved in this family, also require \(j_m-j'\ge3\).
These bounds exclude only finitely many pairs.
Since \(D_{p_m}\) is infinite, we can make the choice.
In this case set \(\mathcal V=\{\nu_m:m\ge1\}\).

In an auxiliary family, the spacing \(j_m-j'\ge3\) holds by
construction. Each block \(k\) lies below level \(2L_k\).
There are at most three original pairs per level. Thus if
\(\nu_m\) is in block \(k\), then
\[
 2^m\le\nu_m\le3(2L_k)=6L_k<2^{k+3}.
\]
Since \(m\) is an integer, \(m<k+3\) gives \(m\le k+2\).
At most one pair is reserved at each stage, so block \(k\)
contains at most \(k+2\) reserved pairs.
Both conditions on \(\mathcal V\) hold. Use
\eqref{eq:diff-progression} for this choice of \(\mathcal V\)
and write \(d=d_{\mathcal V}\).

Let \(Q\) consist of the terms of the reserved pairs and \(U\)
of the terms of the surviving unreserved pairs. For a subsequence
\(A\) of \(T\), let \(n_p(A)\) count its indices
whose terms are coprime to \(p\). The prime condition gives
\(n_p(T)=\infty\), and \(F\) is finite, so \(n_p(T\setminus F)=\infty\).
The selection rule gives
\[
 p\in\mathcal P
 \qquad\Longrightarrow\qquad
 n_p(Q)\ge\#\{m:p_m=p\}=\infty .
\]
If \(p\notin\mathcal P\), all surviving pairs together contain
at most \(2\#D_p\) terms coprime to \(p\). Let \(K_0\) count the
indices of \(T\setminus F\) lying outside \(R\) and the surviving
pairs. They belong to the finitely many discarded pairs. Thus
\[
 n_p(T\setminus F)\le n_p(R)+2\#D_p+K_0,\qquad \#D_p<\infty.
\]
Hence \(n_p(R)=\infty\) for \(p\notin\mathcal P\).
In both cases \(n_p(R\cup Q)=\infty\).

Let \(u_1,\ldots,u_t\) be representatives of the residues modulo
\(d\) that occur infinitely often in \(R\cup Q\).

Fix a prime \(p\mid d\). There are infinitely many terms in
\(R\cup Q\) coprime to \(p\) and only \(d\) residue classes
modulo \(d\). Some class therefore contains infinitely many of
these terms. It is one of the recurring classes \(u_i\), and
congruence modulo \(d\) implies congruence modulo \(p\), so
\(p\nmid u_i\). This holds for every prime divisor of \(d\).
Thus
\[
 \gcd(d,u_1,\ldots,u_t)=1.
\]
By B\'ezout's identity there are
integers \(\beta_0,\ldots,\beta_t\) such that
\[
 \beta_0d+\sum_{i=1}^t\beta_i u_i=1 .
\]
Take \(d\) terms from each recurring class to form a finite
subsequence \(P\) of \(R\cup Q\). For a residue \(r\) modulo \(d\),
choose \(b_i\in\ip0{d-1}\) with \(b_i\equiv r\beta_i\pmod d\).
The B\'ezout identity and the choice of the coefficients give
\[
 \sum_{i=1}^t b_i u_i
 \equiv r\sum_{i=1}^t\beta_i u_i
 =r(1-\beta_0d)\equiv r\pmod d .
\]
Use \(b_i\) of the selected terms in class \(u_i\). Their sum is
congruent to \(r\) modulo \(d\). So \(\FS(P)\) meets every class.

Let \(F'\) be the set of indices of \(P\), and set
\(R'=R\setminus F'\). The finite deletion estimate in
Lemma~\ref{lem:gaps} gives \eqref{eq:gap-condition} for \(R'\).

The subsequence \(P\) uses only base indices and reserved pair
indices. These are disjoint from \(U\), so every unreserved pair
survives the deletion of \(F'\). The differences
\(\Delta_{\mathcal V}\) therefore still satisfy
\eqref{eq:diff-progression} with the same step \(d\).

Thus Lemma~\ref{lem:pairs} applies to \(R'\) and the pairs in \(U\).
It gives an integer \(a\ge0\) such that
\[
 a+d\Nzero\subseteq\FS(R'\cup U)
 \subseteq\FS\bigl(T\setminus(F\cup F')\bigr).
\]
Fix an integer \(N\ge a+\max\FS(P)\). Choose \(v\in\FS(P)\) with
\(v\equiv N-a\pmod d\). Then
\begin{align*}
 N-v&\ge N-\max\FS(P)\ge a,\\
 N-v&\equiv N-(N-a)\equiv a\pmod d .
\end{align*}
Thus \(N-v=a+md\) for an integer \(m\ge0\). The representations
of \(N-v\) and \(v\) use disjoint indices, so
\[
 N\in \FS(R'\cup U)+\FS(P)\subseteq\FS(T\setminus F).
\]
All sums used above belong to \(\FS(T\setminus F)\) by inclusion
of the selected indices. This proves completeness after the arbitrary
finite deletion \(F\).

\smallskip
\noindent\textbf{Case 1.2.} \(T\) does not satisfy
\eqref{eq:prime-condition}. Take a prime \(p\) for which
\(F_p=\{n\in\N:p\nmid t_n\}\) is finite. Every term outside \(F_p\)
is divisible by \(p\), so
\[
 \FS(T\setminus F_p)\subseteq p\Z .
\]
This set misses all positive integers congruent to \(1\) modulo \(p\).
Thus \(T\) is not strongly complete.

\smallskip
\noindent\textbf{Case 2.} \(\sum_n1/E(n)<\infty\).
Set \(x_n=\lceil M E(n)\rceil\) with \(M\ge1\) large enough that
\(\sum_n1/x_n\le M^{-1}\sum_n1/E(n)\) is below the threshold in
Burr and Erd\H{o}s \cite[Theorem~2.1]{BE}. Their theorem gives,
for every \(S\), a perturbation that destroys subcompleteness
and satisfies \(0\le t_n-s_n\le x_n\le 2M E(n)\).
\end{proof}

\section{A counterexample and a corollary}

\begin{proposition}\label{prop:irregular}
There is a nondecreasing integer bound \(n\le E(n)\ll2^n/\sqrt n\)
with \(\sum_n1/E(n)=\infty\) such that every nondecreasing sequence
of positive integers admits an \(O(E(n))\) perturbation that is
not subcomplete.
\end{proposition}
\begin{proof}
Put \(N_0=0\) and \(N_1=16\). For \(j\ge1\), set
\[
 N_{j+1}=\left\lfloor\frac{2^{N_j}}{\sqrt{N_j}}\right\rfloor .
\]
For integers \(m\ge16\), the ratio \(2^m/m^2\) increases and is
at least \(4\). Thus \(2^{N_j}\ge4N_j^2\) and
\(2^{N_j}/\sqrt{N_j}\ge4N_j\).
Taking the integer part of a real number at least \(2\) preserves
at least half its size. Thus
\[
 N_{j+1}\ge\frac{2^{N_j}}{2\sqrt{N_j}}
 \ge 2N_j,
 \qquad N_{j+1}\asymp\frac{2^{N_j}}{\sqrt{N_j}} .
\]
Take \(E(n)=N_j\) for \(N_{j-1}<n\le N_j\). This function is
nondecreasing and \(E(n)\ge n\). For \(j\ge2\) and
\(N_{j-1}<n\le N_j\), monotonicity of \(2^n/\sqrt n\) gives
\[
 E(n)=N_j\le\frac{2^{N_{j-1}}}{\sqrt{N_{j-1}}}
 \le\frac{2^n}{\sqrt n}.
\]
The first block is finite, so \(E(n)\ll2^n/\sqrt n\) for all \(n\).
At the jumps, \(E(N_j+1)=N_{j+1}\asymp 2^{N_j}/\sqrt{N_j}\), so
\[
 \frac{\log E(N_j+1)}{N_j+1}\longrightarrow\log 2 .
\]
At the end of each block,
\(\log E(N_j)/N_j=\log N_j/N_j\to0\).
Together with \(1\le E(n)\ll 2^n/\sqrt n\), these limits give
\[
 \liminf_{n\to\infty}\frac{\log E(n)}n=0,\qquad
 \limsup_{n\to\infty}\frac{\log E(n)}n=\log 2.
\]
Moreover,
\[
 \sum_{N_{j-1}<n\le N_j}\frac1{E(n)}
 =\frac{N_j-N_{j-1}}{N_j}\ge\frac12 .
\]
Summing over blocks gives \(\sum_n1/E(n)=\infty\).

Fix a nondecreasing reference sequence \(S\).

\smallskip
\noindent\textbf{Case 1.} \(S\) is not subcomplete. Take \(T=S\).

\smallskip
\noindent\textbf{Case 2.} \(S\) is subcomplete.
By \eqref{eq:growth-bound}, \(s_n\le K2^n\) for some \(K>0\).
Since \(N_j\to\infty\), choose \(J\ge1\) large enough that
\[
 \sqrt{N_J}>\frac{4(16K+1)}{1-2^{-1/2}} .
\]
Start an infinite continued fraction with \([0;N_J,\ldots]\).
Index its convergents from \(J-1\). The first two are
\[
 \frac{p_{J-1}}{q_{J-1}}=\frac01,\qquad
 \frac{p_J}{q_J}=\frac1{N_J}.
\]
Given \(q_{j-1},q_j\) for \(j\ge J\), use the partial quotient
\[
 a_{j+1}=\left\lfloor\frac{N_{j+1}-q_{j-1}}{q_j}\right\rfloor .
\]
We use the induction hypothesis
\[
 q_{j-1}\le q_j,\qquad \frac{N_j}{2}<q_j\le N_j .
\]
It holds at \(j=J\) since \(q_{J-1}=1\) and \(q_J=N_J\).
Assume it holds at \(j\).
\begin{enumerate}
\item Since \(N_{j+1}\ge2N_j\ge q_{j-1}+q_j\), the expression
inside the floor is at least \(1\), so \(a_{j+1}\ge1\).
\item The recurrence for \(q_{j+1}\) and the bounds
\(x-1<\lfloor x\rfloor\le x\) give
\[
 N_{j+1}-q_j<q_{j+1}=a_{j+1}q_j+q_{j-1}\le N_{j+1}.
\]
\item Since \(q_j\le N_j\le N_{j+1}/2\), the strict lower bound in
the preceding step gives \(q_{j+1}>N_{j+1}/2\ge q_j\).
\end{enumerate}
This proves the induction step.
The infinite continued fraction defines an irrational \(\theta\).
We use \(q_J\) for the entire initial segment up to \(N_J\), then
use \(q_j\le N_j=E(n)\) on each subsequent block. The upper bounds
on the denominators control the rounding error. The lower bounds
on \(q_j\) and \(q_{j+1}\) control the approximation error
\(|\theta-p_j/q_j|\) on each block.

Partition \(\N\) into the intervals
\[
 I_j=
 \begin{cases}
  \ip1{N_J}, & j=J,\\
  \ip{N_{j-1}+1}{N_j}, & j>J.
 \end{cases}
\]
For \(n\in I_j\), set \(t_n=q_j\lceil s_n/q_j\rceil\).
Here \(q_j\) and \(\lceil s_n/q_j\rceil\) are positive integers,
so \(t_n\) is a positive integer. The rounding error satisfies
\[
 0\le t_n-s_n<q_j
 \le
 \begin{cases}
  N_J E(n), & n\in I_J,\\
  E(n), & n\in I_j,\ j>J .
 \end{cases}
\]
On \(I_J\) this uses \(q_J=N_J\) and \(E(n)\ge1\). Thus \(T\) is
an \(O(E(n))\) perturbation with constant \(N_J\). For \(n\in I_j\),
\(t_np_j/q_j=p_j\lceil s_n/q_j\rceil\in\Z\).
The convergent estimate \cite{khinchin} gives, for \(n\in I_j\),
\[
 \dist{t_n\theta}\le t_n|\theta-p_j/q_j|
 \le\frac{s_n+q_j}{q_jq_{j+1}} .
\]
Since \(I_j\subseteq\ip1{N_j}\), we have \(\#I_j\le N_j\). Also
\[
 \sum_{n\in I_j}s_n
 \le K\sum_{n=1}^{N_j}2^n
 =K(2^{N_j+1}-2)\le K2^{N_j+1}.
\]
Summing the bound on \(\dist{t_n\theta}\) and using
\(q_j>N_j/2\) and \(q_{j+1}>N_{j+1}/2\) gives
\begin{align*}
 \sum_{n\in I_j}\dist{t_n\theta}
 &\le\frac{K2^{N_j+1}}{q_jq_{j+1}}+\frac{N_j}{q_{j+1}}\\
 &\le\frac{8K2^{N_j}}{N_jN_{j+1}}+\frac{2N_j}{N_{j+1}} .
\end{align*}
Substituting \(N_{j+1}\ge 2^{N_j}/(2\sqrt{N_j})\) in both
terms and using \(2^{N_j}\ge4N_j^2\) in the second, we obtain
\begin{align*}
 \frac{8K2^{N_j}}{N_jN_{j+1}}
 &\le\frac{8K2^{N_j}}{N_j\bigl(2^{N_j}/(2\sqrt{N_j})\bigr)}
 =\frac{16K}{\sqrt{N_j}},\\
 \frac{2N_j}{N_{j+1}}
 &\le\frac{2N_j}{2^{N_j}/(2\sqrt{N_j})}
 =\frac{4N_j^{3/2}}{2^{N_j}}
 \le\frac1{\sqrt{N_j}}.
\end{align*}
Adding the two bounds gives
\[
 \sum_{n\in I_j}\dist{t_n\theta}\le\frac{16K+1}{\sqrt{N_j}}.
\]
Since \(N_j\ge 2^{j-J}N_J\), we get
\begin{align*}
 \sum_n\dist{t_n\theta}
 &\le (16K+1)\sum_{j\ge J} N_j^{-1/2}\\
 &\le \frac{16K+1}{\sqrt{N_J}}\sum_{i\ge0}2^{-i/2}
 =\frac{16K+1}{(1-2^{-1/2})\sqrt{N_J}}.
\end{align*}
By the choice of \(J\), this upper bound is less than \(1/4\).
Burr and Erd\H{o}s \cite[Lemma~2.1]{BE} then bound the relative
density of \(\FS(T)\) in every infinite arithmetic progression
by \(2\sum_n\dist{t_n\theta}<1/2\). Thus \(T\) is not subcomplete.
\end{proof}

\begin{corollary}[Logarithmic perturbations]\label{cor:log-endpoint}
There exists a strictly increasing sequence \(S=(s_n)\) of positive
integers with \(s_n^{1/n}\to2\) whose \(O(n\log n)\) perturbations
are all strongly subcomplete. Each is strongly complete if and
only if it satisfies \eqref{eq:prime-condition}. For each \(a\le1\),
the same \(S\) works with error \(O(n(\log n)^a)\).
For \(a>1\), each reference sequence admits an
\(O(n(\log n)^a)\) perturbation that destroys subcompleteness.
\end{corollary}
\begin{proof}
For \(a\ge1\), set \(E_a(n)=\max\{1,n(\log(n+1))^a\}\).
This bound is nondecreasing and \(\log E_a(n)=O(\log n)=o(n)\).
For each fixed \(a\ge1\), \(E_a(n)/(n(\log n)^a)\to1\).
By the integral test and the change of variables \(u=\log x\),
the series \(\sum_n 1/E_a(n)\) has the same convergence behavior as
\[
 \int_2^\infty\frac{dx}{x(\log x)^a}
 =\int_{\log 2}^\infty\frac{du}{u^a}.
\]

\smallskip
\noindent\textbf{Case 1.} \(a\le1\). At \(a=1\) the last integral
is \(\int_{\log 2}^\infty du/u\), which diverges.
The positive part of
Theorem~\ref{thm:subexp} applied to \(E_1\) gives the claimed
reference sequence and the criterion for strong completeness.
For every \(a\le1\), \((\log n)^a\le\log n\) when \(n\ge e\),
so the same sequence works for \(O(n(\log n)^a)\).

\smallskip
\noindent\textbf{Case 2.} \(a>1\). The integral is
\((\log 2)^{1-a}/(a-1)<\infty\). The negative part of
Theorem~\ref{thm:subexp} applied to \(E_a\) gives a perturbation
that destroys subcompleteness.
\end{proof}

Let \(S\) be the sequence in Corollary~\ref{cor:log-endpoint}.
For every \(\varepsilon>0\) and \(n\ge3\),
\[
 n^{1-\varepsilon}\le n\le n\log n .
\]
Thus every \(O(n)\) perturbation of \(S\) is strongly subcomplete,
as required for the negative answer to Question~\ref{q:linear}.

Since \(s_n^{1/n}\to2\), we have \(s_n/n^b\to\infty\) for every
fixed \(b>0\). The same \(S\) has strongly subcomplete
\(O(n^{1-\varepsilon})\) perturbations for every \(\varepsilon>0\),
as required for the affirmative answer to Question~\ref{q:superpoly}.
If finitely many perturbed terms are nonpositive under the convention
of \cite[p.~447]{BE}, they may be replaced by the corresponding
\(s_n\) and then deleted.

\section*{Declaration of AI use}

The author used ChatGPT and Codex (OpenAI) for literature searches,
manuscript preparation, and assistance in developing and checking
mathematical arguments. The author takes full responsibility for
the manuscript.

\end{document}